\documentclass[12pt,oneside,reqno]{amsart}
\usepackage{lmodern}
\usepackage[T1]{fontenc}
\usepackage[utf8]{inputenc}
\usepackage{xcolor}
\usepackage{mathtools}
\usepackage{amstext}
\usepackage{amsthm}
\usepackage{amssymb}
\usepackage[a4paper]{geometry}
\PassOptionsToPackage{normalem}{ulem}
\usepackage{ulem}
\usepackage{microtype}
\usepackage[bookmarks=true,bookmarksnumbered=false,bookmarksopen=false,
 breaklinks=false,pdfborder={0 0 1},backref=false,colorlinks=true]
 {hyperref}
\hypersetup{
 linkcolor=refblue,citecolor=refblue,urlcolor=refblue}

\makeatletter

\providecolor{lyxadded}{rgb}{0,0,1}
\providecolor{lyxdeleted}{rgb}{1,0,0}
\DeclareRobustCommand{\mklyxadded}[1]{\textcolor{lyxadded}\bgroup#1\egroup}
\DeclareRobustCommand{\mklyxdeleted}[1]{\textcolor{lyxdeleted}\bgroup\mklyxsout{#1}\egroup}
\DeclareRobustCommand{\mklyxsout}[1]{\ifx\\#1\else\sout{#1}\fi}
\numberwithin{equation}{section}
\numberwithin{figure}{section}

\usepackage{xcolor}
\definecolor{refblue}{RGB}{21,67,103}
\allowdisplaybreaks[2]

\makeatother

\providecommand\theoremname{Theorem}
\theoremstyle{plain}
\newtheorem{thm}{\protect\theoremname}[section]
\providecommand\lemmaname{Lemma}
\newtheorem{lem}[thm]{\protect\lemmaname}
\providecommand\remarkname{Remark}
\theoremstyle{remark}
\newtheorem{rem}[thm]{\protect\remarkname}
\providecommand\corollaryname{Corollary}
\theoremstyle{plain}
\newtheorem{cor}[thm]{\protect\corollaryname}
\begin{document}
\title{Calderón-Zygmund operators map $L^{1}(M_{L\log\log L}w)$ into $L^{1,\infty}(w)$}
\author{Israel P. Rivera-Ríos}
\address{Departamento de Análisis Matemático, Estadística e Investigación Operativa
y Matemática Aplicada. Facultad de Ciencias. Universidad de Málaga
(Málaga, Spain).}
\email{israelpriverarios@uma.es}
\begin{abstract}
In this note we show that Calderón-Zygmund operators map $L^{1}(M_{L\log\log L}w)$
into $L^{1,\infty}(w)$ providing a positive answer to a question
left open by Caldarelli, Lerner and Ombrosi and by Domingo-Salazar,
Lacey and Rey \cite{CLO,DLR}. As a consequence of that result we
also settle a question left by the author in an earlier work on the
dual Muckenhoupt-Wheeden inequalities.
\end{abstract}

\maketitle

\section{Introduction and Main Result}\label{sec:main}

We say that a function $w\geq0$ on $\mathbb{R}^{d}$ is a weight
if it is locally integrable. In what follows we will write $w(E)=\int_{E}w\,dx$.
Quantitative weighted estimates have been a fruitful field of research
in the last years, especially since Hytönen proved the $A_{2}$ conjecture
for general Calderón-Zygmund operators. Related to that problem arose
a number of relevant questions. Among them questions related to the
optimal endpoint estimates precisely for Calderón-Zygmund operators.
We recall that $w\in A_{1}$ if
\[
[w]_{A_{1}}=\left\Vert \frac{Mw}{w}\right\Vert _{L^{\infty}}<\infty.
\]
Having the possibility of settling the $A_{2}$ conjecture via extrapolation,
Lerner, Ombrosi and Pérez \cite{LOPA1} showed that for Calderón-Zygmund
operators 
\[
\sup_{\lambda>0}\lambda w\big(\{|Tf|>\lambda\}\big)\le C_{T}[w]_{A_{1}}\log(e+[w]_{A_{1}})\int_{\mathbb{R}^{d}}|f|w\,dx.
\]
In case of being able to remove the logarithmic factor that estimate
would have implied the $A_{2}$ conjecture. However that is not possible.
Some power of that term was shown to be necessary by Nazarov, Reznikov,
Vasyunin and Volberg \cite{NRVV} for dyadic models. Later on it was
shown to be optimal for the Hilbert transform by Lerner, Nazarov and
Ombrosi \cite{LNO}, closing that problem.

A stronger problem related to that one was the so called Muckenhoupt-Wheeden
conjecture. By analogy with the Fefferman-Stein inequality for the
maximal function, namely 
\[
\sup_{\lambda>0}\lambda w\big(\{Mf>\lambda\}\big)\le C_{T}\int_{\mathbb{R}^{d}}|f|Mw\,
\]
the Muckenhoupt-Wheeden conjecture wondered whether
\[
\sup_{\lambda>0}\lambda w\big(\{|Hf|>\lambda\}\big)\le C_{T}\int_{\mathbb{R}^{d}}|f|Mw.
\]
Reguera and Thiele disproved that estimate \cite{RT}. To continue
our discussion we need some definitions. We say that a function $A:[0,\infty)\rightarrow[0,\infty)$
is a Young function if it is convex, non decreasing, $A(0)=0$ and
$\lim_{t\rightarrow\infty}\frac{A(t)}{t}=\infty$ For cubes with sides
parallel to the axes set 
\[
\|w\|_{A,Q}=\inf\left\{ \lambda>0:\left\langle A\left(\frac{w}{\lambda}\right)\right\rangle {}_{Q}\le1\right\} ,\qquad M_{A}w(x)=\sup_{Q\ni x}\|w\|_{A,Q}.
\]
Note that for $A(t)=t^{r}$ we recover the standard $L^{r}$ averages.
Some other functions that we will consider will be 
\begin{align*}
\Psi_{\rho}(t) & =t(\log(e+t))^{\rho}\qquad\rho>0\\
A_{\rho}(t) & =t(\log(\log(e^{e}+t)))^{\rho}\qquad\rho>0
\end{align*}
Abusing notation we will denote the corresponding maximal functions
$M_{L(\log L)^{\rho}}$, $M_{L(\log\log L)^{\rho}}$ respectively.
In the remainder of the paper we will drop the subscript for $A_{\rho}$
in the case $\rho=1$. 

A decade before Reguera and Thiele negative result, Pérez \cite{P}
showed that for every $0<\varepsilon<1$,
\[
\sup_{\lambda>0}\lambda w\big(\{|Tf|>\lambda\}\big)\le C_{\varepsilon}\int_{\mathbb{R}^{d}}|f|M_{L(\log L)^{\varepsilon}}w
\]
for some constant $C_{\varepsilon}$ that blows up when $\varepsilon\rightarrow0$.
Later on he showed in a joint work with Hytönen \cite{HP} that $C_{\varepsilon}\lesssim\frac{1}{\varepsilon}$.
Relying upon sparse domination techniques, Domingo-Salazar, Lacey
and Rey \cite{DLR} proved that for every $0<\varepsilon<1$, 
\[
\sup_{\lambda>0}\lambda w\big(\{|Tf|>\lambda\}\big)\le c\frac{1}{\varepsilon}\int_{\mathbb{R}^{d}}|f|M_{L(\log\log L)^{1+\varepsilon}}w.
\]
Shortly after, pushing forward Reguera and Thiele construction, Caldarelli,
Lerner and Ombrosi \cite{CLO} showed that if 
\[
\lim_{t\rightarrow\infty}\frac{\Phi(t)}{t\log\log(e^{e}+t)}=0,
\]
then 
\[
\sup_{\lambda>0}\lambda w\big(\{|Hf|>\lambda\}\big)\le c_{\Phi}\int_{\mathbb{R}}|f|M_{\Phi(L)}w
\]
where $H$ is the Hilbert transform, fails. Namely for every $c_{\Phi}>0$there
exists some function $f$, some weight $w$ and some level $\lambda>0$
such that the inequality does not hold. Note that in terms of functions
of the form
\[
\Phi(t)=t(\log(\log(e^{e}+t)))^{\rho}
\]
Caldarelli, Lerner and Ombrosi result says that the inequality fails
for $0<\rho<1$ and Reguera and Thiele for the case $\rho=0$. It
remained an open question what happens for $\rho=1$. The purpose
of this note is to address that question. Before stating our solution
to such a question we recall that a family $\mathcal{S}$ in a dyadic
grid is $\eta$-sparse, $0<\eta\le1$, if there exist pairwise disjoint
measurable $E_{Q}\subseteq Q$ with $|E_{Q}|\ge\eta|Q|$ for all $Q\in\mathcal{S}$.
For $g\ge0$ write 
\[
\mathcal{A}_{\mathcal{S}}g=\sum_{Q\in\mathcal{S}}\langle g\rangle_{Q}\chi_{Q}
\]
where $\langle g\rangle_{Q}=\frac{1}{|Q|}\int_{Q}g\,dx$. At this
point we are in the position to state our result.
\begin{thm}
\label{thm:main}For every $\eta$-sparse family, every weight $w$
and every locally integrable $f$ 
\begin{equation}
\sup_{\lambda>0}\lambda w\big(\{\mathcal{A}_{\mathcal{S}}|f|>\lambda\}\big)\le C_{\eta}\int_{\mathbb{R}^{d}}|f|M_{L\log\log L}w\,dx.\label{eq:sparse}
\end{equation}
Consequently, if $T$ is an $L^{2}$-bounded Calderón--Zygmund operator
with a Dini-continuous standard kernel, then for every compactly supported
$f\in L^{1}(\mathbb{R}^{d})$, 
\begin{equation}
\sup_{\lambda>0}\lambda w\big(\{|Tf|>\lambda\}\big)\le C_{d,T}\int_{\mathbb{R}^{d}}|f|M_{L\log\log L}w\,dx.\label{eq:cz}
\end{equation}
\end{thm}

The remainder of the paper is organized as follows. In section \ref{sec:select}
we provide the proof of our main result, which boils down to settle
a suitable selection Lemma. The next two sections are devoted to settle
that selection lemma. Finally in the last section we establish the
result on the dual Muckenhoupt-Wheeden problem announced in the abstract.

\section{Proof of the Main Result}\label{sec:select}

Our main result will follow almost immediately from a suitable selection
lemma. To present that result first we need a few definitions.

Fix a finite sparse tree $\mathcal{T}$ with largest cube $Q_{0}$.
We use half-open cubes, ordered by inclusion. Any two cubes are nested
or disjoint. Its children are the maximal proper members inside a
given cube. For $Q\in\mathcal{T}$ let 
\[
n_{Q}(x)=\sum_{P\in\mathcal{T}:\,P\subseteq Q}\mathbf{1}_{P}(x).
\]
Thus $n_{Q}$ counts the remaining cubes on a path, including $Q$.
Define the following maximal average, taken to be zero off the root,
\[
\mathcal{M}_{\mathcal{T}}v(y)=\max_{Q\in\mathcal{T}:\,Q\ni y}\langle v\log(e+n_{Q})\rangle_{Q}.
\]

\begin{lem}[Selection lemma]
\label{lem:select}Assume that $v$ is locally integrable weight.
There exists a measurable $G\subseteq Q_{0}$ with $v(G)\ge v(Q_{0})/2$
such that 
\begin{equation}
\sum_{Q\in\mathcal{T}:\,Q\ni y}\frac{v(G\cap Q)}{|Q|}\le C_{\eta}\mathcal{M}_{\mathcal{T}}v(y)\qquad(y\in Q_{0}).\label{eq:selection}
\end{equation}
Moreover $\mathcal{M}_{\mathcal{T}}v\le C_{\eta}M_{A}(v\mathbf{1}_{Q_{0}})$,
where as above, $A(t)=t\log(\log(e^{e}+t))$.
\end{lem}

Assuming that we have settled this Lemma, a task that we accomplish
in the next two sections, we prove Theorem \ref{thm:main}.
\begin{proof}[Proof of Theorem~\ref{thm:main} given Lemma~\ref{lem:select}]
Take first a finite $\mathcal{S}$ and set $E=\{\mathcal{A}_{\mathcal{S}}|f|>\lambda\}$.
This set lies in the disjoint union of the maximal cubes, so $w(E)<\infty$.
Use the lemma on each tree with $v=w\mathbf{1}_{E}$. Intersect the
selected subsets with $E$ and take their union $G$. Then $G\subseteq E$,
$w(G)\ge w(E)/2$ and $\mathcal{A}_{\mathcal{S}}(w\mathbf{1}_{G})\le C_{\eta}M_{A}w$
everywhere. Symmetry of the positive averaging form gives 
\[
\frac{\lambda}{2}w(E)\le\int_{G}\mathcal{A}_{\mathcal{S}}|f|\,w\,dx=\int_{\mathbb{R}^{d}}|f|\mathcal{A}_{\mathcal{S}}(w\mathbf{1}_{G})\,dx\le C_{\eta}\int_{\mathbb{R}^{d}}|f|M_{A}w\,dx.
\]
For a countable family exhaust by increasing finite subfamilies. The
strict superlevel sets increase to the desired set. This proves \eqref{eq:sparse}.
Combining this result with the well known sparse domination result
for Calderón-Zygmund operators, see for instance \cite[Theorem 3.1 and Remark 4.3]{Lerner}
yields \eqref{eq:cz}.
\end{proof}

\section{Proof of the maximal inequality in \ref{lem:select}}

We now prove Lemma~\ref{lem:select}. All cube indices in the proof
refer to $\mathcal{T}$. Write $\mathcal{D}_{j}(Q)$ for the cubes
$j$ tree generations below $Q$, with $\mathcal{D}_{0}(Q)=\{Q\}$.
We split the proof in pieces that we present in several subsections.

Given a finite $\eta$-sparse family $\mathcal{T},$we know that
\begin{equation}
\sum_{P\subseteq Q}|P|=\int_{Q}n_{Q}\,dx\le\eta^{-1}|Q|.\label{eq:pack}
\end{equation}
Set $m=\lceil2/\eta\rceil$ and $\gamma=(\log2)/(2m)$. The union
of the cubes in $\mathcal{D}_{m}(Q)$ is $\{x\in Q:n_{Q}(x)\ge m+1\}$,
of measure at most $|Q|/2$ by \eqref{eq:pack}. Iteration in each
descendant gives 
\begin{equation}
\sum_{P\in\mathcal{D}_{j}(Q)}|P|\le2^{-\lfloor j/m\rfloor}|Q|\le2e^{-2\gamma j}|Q|\qquad(j\ge0).\label{eq:decay}
\end{equation}
This only uses packing. In particular, the children of $Q$ may fill
$Q$. Summing the exponential tail shows $\langle e^{\gamma n_{Q}}\rangle_{Q}\le C_{\eta}$.
Indeed
\begin{align*}
\int_{Q}e^{\gamma n_{Q}(x)}dx & =\int^{e^{(m+1)\gamma}}_{0}+\int^{\infty}_{e^{(m+1)\gamma}}\left|\left\{ x\in Q\,:\,n_{Q}(x)>\frac{\log t}{\gamma}\right\} \right|dt\\
 & \leq|Q|e^{(m+1)\gamma}+\sum^{\infty}_{j=m}\int^{e^{(j+2)\gamma}}_{e^{(j+1)\gamma}}\left|\left\{ x\in Q\,:\,n_{Q}(x)>\frac{\log t}{\gamma}\right\} \right|dt\\
 & \leq|Q|e^{(m+1)\gamma}+\sum^{\infty}_{j=m}(e^{2\gamma}-e^{\gamma})e^{j\gamma}\left|\left\{ x\in Q\,:\,n_{Q}(x)>j+1\right\} \right|\\
 & \leq|Q|e^{(m+1)\gamma}+\sum^{\infty}_{j=m}(e^{2\gamma}-e^{\gamma})e^{j\gamma}2e^{-2\gamma j}|Q|\leq C_{\eta}|Q|.
\end{align*}
Now we continue as follows. For $s\ge0$ and $n\ge1$ we have 
\begin{equation}
s\log(e+n)\le C_{\eta}\big(A(s)+e^{\gamma n}\big).\label{eq:PwIneq}
\end{equation}
Indeed, if $s\ge e^{\gamma n/2}$ then $e+n\le(1+2/\gamma)\log(e^{e}+s)$
which in turn implies that
\[
s\log(e+n)\leq C_{\eta}A(s).
\]
Otherwise $s\log(e+n)\le e^{\gamma n/2}\log(e+n)\le C_{\eta}e^{\gamma n}$.
Gathering those inequalities yields \eqref{eq:PwIneq}. Note that
precisely from \eqref{eq:PwIneq} it follows that for every $\lambda>0$,
\[
\frac{v(x)}{\lambda}\log(e+n_{Q}(x))\leq C_{\eta}\big(A\left(\frac{v(x)}{\lambda}\right)+e^{\gamma n_{Q}(x)}\big)
\]
Note that if $\|v\|_{A,Q}=0$, then $v=0$ a.e. in $Q$ and there
is nothing to prove. Also the desired estimate holds trivially if
$\|v\|_{A,Q}=\infty$. Hence we may assume that $\|v\|_{A,Q}\in(0,\infty)$.
Averaging over $Q$ and choosing $\lambda=\|v\|_{A,Q}$, we have that
$\left\langle A\left(\frac{v}{\|v\|_{A,Q}}\right)\right\rangle _{Q}\le1$,
and then 
\begin{align*}
\left\langle \frac{v}{\|v\|_{A,Q}}\log(e+n_{Q})\right\rangle _{Q} & \leq C_{\eta}\left\langle A\left(\frac{v}{\|v\|_{A,Q}}\right)\right\rangle _{Q}+C_{\eta}\left\langle e^{\gamma n_{Q}}\right\rangle _{Q}\\
 & \leq C_{\eta}.
\end{align*}
Consequently
\begin{equation}
\langle v\log(e+n_{Q})\rangle_{Q}\le C_{\eta}\|v\|_{A,Q}.\label{eq:lux}
\end{equation}
This proves the maximal comparison in the lemma, namely, $\mathcal{M}_{\mathcal{T}}v\le C_{\eta}M_{A}(v\mathbf{1}_{Q_{0}})$.
If the norm is infinite the inequality is automatic.

\section{Proof of Lemma \ref{lem:select}. The selection procedure}

\subsection{Some notation}
\begin{itemize}
\item Dyadic numbers will be relevant as well in our construction. We shall
denote them by $\mathcal{L}=\{2^{k}:k=0,1,\ldots\}$.
\item As above, given a tree of dyadic cubes $\mathcal{T}$ and $Q\in\mathcal{T}$,
we shall write $\mathcal{D}_{j}(Q)$ for the cubes $j$ tree generations
below $Q$, with $\mathcal{D}_{0}(Q)=\{Q\}$.
\end{itemize}

\subsection{A reduction to paths}

If $v(Q_{0})=0$ take $G=Q_{0}$. Otherwise delete the cubes of zero
$v$-mass, together with their descendants. All ancestors of each
remaining cube stay in the tree. Recompute $n_{Q}$ on this tree.
Its values are unchanged $v$-almost everywhere, so all the weighted
averages are preserved. We will denote
\begin{equation}
\rho_{Q}=\frac{v(Q)}{|Q|},\qquad Z_{Q}=\frac{1}{v(Q)}\int_{Q}\log(e+n_{Q})\,vdx,\qquad B_{Q}=\max_{R\supseteq Q}\rho_{R}Z_{R}.\label{eq:vars}
\end{equation}
In particular $Z_{Q}\ge1$ and $\rho_{Q}Z_{Q}=\langle v\log(e+n_{Q})\rangle_{Q}$.
At each $x\in Q_{0}$ list the cubes containing $x$ in order as $Q_{0},Q_{1},\ldots,Q_{d(x)}$,
and use subscripts $i$ for the values at $Q_{i}$. The numbers $B_{i}$
are positive and nondecreasing. We seek a set $G$ of at least half
the $v$-mass on which 
\begin{equation}
\sum^{t}_{i=0}\rho_{i}\le C_{\eta}B_{t}\qquad\text{for every }0\le t\le d(x).\label{eq:path}
\end{equation}

To see why all initial segments matter, fix any $y\in Q_{0}$, possibly
outside $G$. Choose the smallest cube $Q$ containing $y$ with $v(G\cap Q)>0$.
If there is none, the sum in \eqref{eq:selection} vanishes. Otherwise
choose $x\in G\cap Q$. The ancestors of $Q$, including $Q$, are
precisely the initial segment of the path of $x$ ending at $Q$.
Every cube through $y$ contributing positive mass is in that segment.
Hence \eqref{eq:path} gives 
\[
\sum_{P\ni y}\frac{v(G\cap P)}{|P|}\le\sum_{P\supseteq Q}\rho_{P}\le C_{\eta}B_{Q}\le C_{\eta}\mathcal{M}_{\mathcal{T}}v(y).
\]
Thus it suffices to prove \eqref{eq:path} on the claimed set.

\subsection{A simultaneous estimate of \eqref{eq:path} for bands}
\begin{lem}
\label{lem:4.1}For each $a\in\mathcal{L}$ 
\begin{equation}
\sum_{Q:\,Z_{Q}\le2a}v(Q)\le2e^{4a}v(Q_{0}).\label{eq:count}
\end{equation}
\end{lem}

\begin{proof}
Indeed, note that if $Z_{Q}\le2a$, 
\[
v\left(\left\{ x\in Q:\log(e+n_{Q})>4a\right\} \right)\leq\frac{1}{4a}\int_{Q}\log(e+n_{Q})v=\frac{v(Q)}{4a}Z_{Q}\leq\frac{v(Q)}{2}.
\]
From this it follows that 
\[
v\left(\left\{ x\in Q:\log(e+n_{Q})\leq4a\right\} \right)\geq\frac{v(Q)}{2}.
\]
Consequently
\begin{align*}
\sum_{Q:\,Z_{Q}\le2a}v(Q) & \leq2\sum_{Q:\,Z_{Q}\le2a}v\left(\left\{ x\in Q:\log(e+n_{Q})\leq4a\right\} \right)\\
 & \leq2\sum_{Q:\,Z_{Q}\le2a}\int_{Q}\chi_{\left\{ x\in Q:n_{Q}\leq e^{4a}\right\} }v\\
 & \leq2\int_{Q_{0}}\sum_{Q\in\mathcal{T},x\in Q}\chi_{\left\{ x\in Q:n_{Q}\leq e^{4a}\right\} }v.
\end{align*}
Now we observe that for each $x$, the cubes that contain $x$ form
a chain
\[
Q_{d(x)}\subsetneq\dots\subsetneq Q_{1}\subsetneq Q_{0}
\]
and we have that $n_{Q_{i}}(x)=d(x)-i+1$. Consequently
\[
\sum_{Q\in\mathcal{T},x\in Q}\chi_{\left\{ x\in Q:n_{Q}\leq e^{4a}\right\} }\leq e^{4a}.
\]
This yields the desired estimate.
\end{proof}

The main lemma of this subsection is the following.
\begin{lem}
\label{lem:band}Let $\mathcal{T}$ be a finite sparse tree with root
$Q_{0}$. There exists a measurable set $F_{1}\subseteq Q_{0}$ satisfying
\[
v(F_{1})\leq\frac{1}{4}v(Q_{0})
\]
 such that for every $x\in Q_{0}\setminus F_{1}$, every $Q\in\mathcal{T}$
containing $x$ and every $a\in\mathcal{L}=\{2^{k}:k=0,1,\ldots\}$
\begin{equation}
\sum_{\substack{R\supseteq Q\\
a\le Z_{R}<2a
}
}\rho_{R}\leq C_{\eta}B_{Q}\label{eq:band}
\end{equation}
\end{lem}

\begin{proof}
Let $Q\in\mathcal{T}$ and $j\geq1$. Let us define 
\[
E_{j}(Q)=\bigcup_{\substack{P\in\mathcal{D}_{j}(Q)\\
\rho_{P}\le e^{\gamma j}\rho_{Q}
}
}P.
\]
The cubes of $\mathcal{D}_{j}(Q)$ are pairwise disjoint and the mass
of the generation-$j$ descendants has exponential decay by \eqref{eq:decay}.
Hence
\begin{equation}
v(E_{j}(Q))=\sum_{\substack{P\in\mathcal{D}_{j}(Q)\\
\rho_{P}\le e^{\gamma j}\rho_{Q}
}
}v(P)\le e^{\gamma j}\rho_{Q}\sum_{P\in\mathcal{D}_{j}(Q)}|P|\le2e^{-\gamma j}v(Q),\label{eq:slow}
\end{equation}
Now for $L$ a positive integer to be chosen we define 
\[
F_{1}=\bigcup_{a\in\mathcal{L}}\bigcup_{R\in\mathcal{T},Z_{R}\leq2a}\bigcup_{j\geq La}E_{j}(R)
\]
By \eqref{eq:slow} and Lemma \ref{lem:4.1} and we have that
\begin{align*}
v(F_{1}) & \leq\sum_{a\in\mathcal{L}}\sum_{R\in\mathcal{T},Z_{R}\leq2a}\sum_{j\geq La}v(E_{j}(R))\\
 & \leq2\sum_{a\in\mathcal{L}}\sum_{R\in\mathcal{T},Z_{R}\leq2a}v(R)\sum_{j\geq La}e^{-\gamma j}\\
 & \leq\frac{2}{1-e^{-\gamma}}\sum_{a\in\mathcal{L}}e^{-\gamma La}\sum_{R\in\mathcal{T},Z_{R}\leq2a}v(R)\\
 & \leq\frac{4}{1-e^{-\gamma}}\sum_{a\in\mathcal{L}}e^{-(\gamma L-4)a}v(Q_{0}).
\end{align*}
Choosing $L=L(\eta)$ large enough we can guarantee that
\[
v(F_{1})\leq\frac{1}{4}v(Q_{0})
\]
 Note that if $x\in Q_{0}\setminus F_{1}$, $a\in\mathcal{L}$ and
$Q,R\in\mathcal{T}$ satisfy that $x\in Q\subseteq R$, $Z_{R}\leq2a$,
$Q\in\mathcal{D}_{j}(R)$ and $j\geq La$, then
\begin{equation}
\rho_{R}<e^{-\gamma j}\rho_{Q},\label{eq:otherRange}
\end{equation}
since otherwise 
\[
\rho_{Q}\leq e^{\gamma j}\rho_{R}
\]
and consequently 
\[
x\in Q\subseteq E_{j}(R)\subseteq F_{1}
\]
which is a contradiction.

Finally we tackle \eqref{eq:band}. Fix $x\in Q_{0}\setminus F_{1}$,
$Q\in\mathcal{T}$ containing $x$ and $a\in\mathcal{L}.$ We write
the ancestor chain as 
\[
Q_{0}\supsetneq Q_{1}\supsetneq\dots\supsetneq Q_{t}=Q.
\]
For simplicity let us call 
\[
\rho_{i}=\rho_{Q_{i}},\qquad Z_{i}=Z_{Q_{i}}.
\]
Now we split with respect to the number of generations between $Q$
and $Q_{i}$
\begin{align*}
\sum_{R\supseteq Q,a\leq Z_{R}<2a}\rho_{R} & =\sum_{0\leq i\leq t,\quad a\leq Z_{i}<2a,\quad t-i<La}\rho_{i}+\sum_{0\leq i\leq t,\quad a\leq Z_{i}<2a,\quad t-i\geq La}\rho_{i}\\
 & =I+II
\end{align*}
We begin with $I$. Note that by the definition of $B_{Q}$ and the
range of indices appearing in this sum 
\[
\rho_{i}=\frac{\rho_{i}}{Z_{i}}Z_{i}\leq\frac{B_{Q}}{Z_{i}}\leq\frac{B_{Q}}{a}.
\]
Since there are at most $La$ indices
\[
I\leq La\frac{B_{Q}}{a}=LB_{Q}.
\]
We continue with $II$. Since for every index in this sum $Q\in\mathcal{D}_{t-i}(Q_{i})$,
$t-i\geq La$, $Z_{i}<2a$ by \eqref{eq:otherRange} 
\[
\rho_{i}\leq e^{-\gamma(t-i)}\rho_{Q}.
\]
Consequently, since $Z_{Q}\geq1$. 
\[
II\leq\rho_{Q}\sum_{j\geq La}e^{-\gamma j}\leq\frac{1}{1-e^{-\gamma}}\rho_{Q}\leq\frac{1}{1-e^{-\gamma}}B_{Q}.
\]
Gathering the estimates for $I$ and $II$ yields the desired conclusion.
Note that since $F_{1}$ was constructed independently of the choices
of $x$, $Q$ and $a$ the estimate holds simultaneously for all the
required choices.
\end{proof}

\subsection{Passing from bands to paths}

At this point our goal is to pass from \eqref{eq:band} to \eqref{eq:path}.
For $x\in Q_{0}$ and $0\leq t\leq d(x)$ we define the set of occupied
bands by 
\[
\mathcal{L}_{t}(x)=\{a\in\mathcal{L}:a\leq Z_{i}<2a\text{ for some }i\in\{0,\dots,t\}\}
\]
Then each index belongs to exactly one band and for $x\in Q_{0}\setminus F_{1}$
we have that \eqref{eq:band} gives
\[
\sum_{0\le i\le t}\rho_{i}=\sum_{a\in\mathcal{L}_{t}(x)}\sum_{\substack{0\le i\le t\\
a\le Z_{i}<2a
}
}\rho_{i}\leq K_{\eta}B_{t}\sharp\mathcal{L}_{t}(x)
\]
and although the sum is finite, its bound depends on the number of
occupied bounds and then it is not uniform in the tree height. Hence
we need to be more precise. Rewriting \eqref{eq:band} using the notation
that we actually employed in the proof of Lemma \ref{lem:band}, off
$F_{1}$ we know that 
\[
\sum_{\substack{0\le i\le t\\
a\le Z_{i}<2a
}
}\rho_{i}\le K_{\eta}B_{t}\qquad(a\in\mathcal{L},\ 0\le t\le d(x)).
\]
We need a bound for $\sum^{t}_{i=0}\rho_{i}$ independent of the number
of ranges visited by $Z_{i}$.

Our strategy will be the following. We will divide the path into blocks
on which $B_{i}$ varies by less than a factor of two. Within a block
we use \eqref{eq:band} only for ranges close to the initial value
of $Z$. To reach any other range $[a,2a)$, the path must cross one
of two pairs of levels. We will mark the cubes at which these crossings
are completed. The crucial gain is a factor $1/a$ in the integral
estimate for their contribution.

\subsubsection{Two estimates on subtrees}
\begin{lem}[Packing below a density threshold]
\label{lem:cap}For every $R\in\mathcal{T}$ and every fixed $h>0$,
\begin{equation}
\sum_{\substack{P\subseteq R\\
\rho_{P}\le h
}
}\rho_{P}v(P)\le\frac{4}{\eta}hv(R).\label{eq:cap}
\end{equation}
The sum includes $R$ if $\rho_{R}\le h$.
\end{lem}

\begin{proof}
For $k\ge0$ put $\mathcal{C}_{k}=\{P\subseteq R:2^{-k-1}h<\rho_{P}\le2^{-k}h\}$
and let $\mathcal{U}_{k}$ consist of its maximal cubes. Every $P\in\mathcal{C}_{k}$
lies in a unique $U\in\mathcal{U}_{k}$. By \eqref{eq:pack}, 
\begin{align*}
\sum_{P\in\mathcal{C}_{k}}\rho_{P}v(P) & =\sum_{P\in\mathcal{C}_{k}}\rho^{2}_{P}|P|\\
 & \le2^{-2k}h^{2}\sum_{U\in\mathcal{U}_{k}}\sum_{P\subseteq U}|P|\le\frac{2^{-2k}h^{2}}{\eta}\sum_{U\in\mathcal{U}_{k}}|U|.
\end{align*}
Since $|U|\le2^{k+1}v(U)/h$ and the maximal cubes are disjoint, this
is at most $2^{1-k}hv(R)/\eta$. Summing in $k$ proves \eqref{eq:cap}.
\end{proof}

\begin{lem}[First visit to an upper level]
\label{lem:hit}Let $0<u<b$ and $Z_{R}\le u$. Let $\mathcal{H}_{b}(R)$
consist of the maximal strict descendants $P$ of $R$ satisfying
$Z_{P}\ge b$. Then 
\[
\sum_{P\in\mathcal{H}_{b}(R)}v(P)\le\frac{u}{b}v(R).
\]
\end{lem}

\begin{proof}
For any pairwise disjoint family $\mathcal{P}$ of descendants of
$R$, we have $n_{P}\le n_{R}$ on each $P\in\mathcal{P}$. Hence
\begin{equation}
\sum_{P\in\mathcal{P}}Z_{P}v(P)=\sum_{P\in\mathcal{P}}\int_{P}\log(e+n_{P}(x))v(x)dx\le Z_{R}v(R).\label{eq:super}
\end{equation}
The cubes in $\mathcal{H}_{b}(R)$ are disjoint. They are exactly
the first cubes reaching $b$ along paths starting at $R$. Apply
\eqref{eq:super} to this family and use $Z_{P}\ge b$ and $Z_{R}\le u$.
\end{proof}

Thus at most a fraction $u/b$ of the mass of a low cube ever reaches
the upper level. This estimate uses only \eqref{eq:super}. The values
of $Z$ may increase along individual paths.

\subsubsection{Counting repeated crossings}

Fix two levels $0<u<b$. Along the path $Q_{0},\ldots,Q_{d(x)}$ label
a cube low if $Z_{i}\le u$ and high if $Z_{i}\ge b$. Ignore the
intermediate values. We consider a list of indices as follows. Among
the labelled cubes, we retain the first cube of each consecutive run
of equal labels. Note that the retained labels alternate.

An \emph{upcrossing} is completed at a retained high cube preceded
in the retained list by a low cube. A \emph{downcrossing} is completed
at a retained low cube preceded by a high cube. Observe that the first
retained cube never completes a crossing. Write $\mathcal{U}(u,b)$
and $\mathcal{D}(u,b)$ for the respective families of cubes where
an upcrossing or a downcrossing are completed respectively. If we
call $\mathfrak{M}(\mathcal{C})$ the family of all inclusion maximal
members of $\mathcal{C}$ with repetitions removed in the unions we
have that
\begin{align*}
\mathcal{U}(u,b) & =\bigcup_{R\in\mathcal{T},Z_{R}\leq u}\mathfrak{M}\left\{ P\in\mathcal{T}\,:\,P\subsetneq R,Z_{P}\geq b\right\} \\
\mathcal{D}(u,b) & =\bigcup_{R\in\mathcal{T},Z_{R}\geq b}\mathfrak{M}\left\{ P\in\mathcal{T}\,:\,P\subsetneq R,Z_{P}\leq u\right\} 
\end{align*}

Denote by $\mathcal{V}(u,b)$ the family of all retained low cubes,
including an initial low cube when present.

Whether a cube is retained and which crossing it completes depend
only on its value and the values at its ancestors. Thus paths passing
through the same cube assign it the same status. The three families
are well defined on the entire tree. For the sake of clarity we present
now a toy example.

\noindent\textbf{Example.} For $u=2$ and $b=4$, consider the following
part of a path starting at the root, 
\[
\begin{array}{c|rrrrrrrrr}
i & 0 & 1 & 2 & 3 & 4 & 5 & 6 & 7 & 8\\
\hline Z_{i} & 5 & 3 & 2 & 2 & 3 & 7 & 6 & 2 & 4
\end{array}
\]
The retained indices are $0,2,5,7,8$. The downcrossings end at $2,7$
and the upcrossings at $5,8$. In particular the visit at $3$ does
not start a second upcrossing, and the jump to $7$ completes an upcrossing
even though the path skips the value $4$.
\begin{lem}[Mass of all completed crossings]
\label{lem:cross}For every $0<u<b$, 
\[
\sum_{P\in\mathcal{U}(u,b)}v(P)\le\frac{u}{b-u}v(Q_{0}),\qquad\sum_{P\in\mathcal{D}(u,b)}v(P)\le\frac{b}{b-u}v(Q_{0}).
\]
\end{lem}

\begin{proof}
For a family $\mathcal{C}$ write 
\[
N_{\mathcal{C}}(x)=\sum_{P\in\mathcal{C}}\mathbf{1}_{P}(x),\qquad S(\mathcal{C})=\int_{Q_{0}}N_{\mathcal{C}}(x)v(x)dx=\sum_{P\in\mathcal{C}}v(P).
\]
Suppress the parameters $u,b$ in the family names. Cubes in a family
may be nested. The multiplicity in $N_{\mathcal{C}}$ counts every
visit on the path.

\noindent\textbf{Step 1. Count the low cubes.} Every downcrossing
ends at a retained low cube. Between any two consecutive retained
low cubes there is an upcrossing. Hence on each path 
\[
N_{\mathcal{D}}\le N_{\mathcal{V}}\le1+N_{\mathcal{U}}.
\]
The extra one allows for a first low cube even if the path never reaches
$b$. Integration gives 
\[
S(\mathcal{D})\le S(\mathcal{V})\le v(Q_{0})+S(\mathcal{U}).
\]

\noindent\textbf{Step 2. Bound the mass that reaches the next high
cube.} For each $R\in\mathcal{V}$, the upcrossings starting at $R$
end precisely at the cubes of $\mathcal{H}_{b}(R)$. Indeed, until
the first visit to $Z\ge b$, any further low values belong to the
same run as $R$. Conversely, each upcrossing has a unique preceding
retained low cube, determined by its chain of ancestors. Thus each
completion cube is counted once in the following sum. By Lemma~\ref{lem:hit},
\[
S(\mathcal{U})=\sum_{R\in\mathcal{V}}\sum_{P\in\mathcal{H}_{b}(R)}v(P)\le\frac{u}{b}S(\mathcal{V}).
\]
Disjointness is needed only within $\mathcal{H}_{b}(R)$ for a fixed
$R$.

\noindent\textbf{Step 3. Combine the two inequalities.} We obtain
\[
S(\mathcal{V})\le v(Q_{0})+\frac{u}{b}S(\mathcal{V}).
\]
The tree is finite and $u/b<1$, so $S(\mathcal{V})\le bv(Q_{0})/(b-u)$.
The bounds for $\mathcal{D}$ and $\mathcal{U}$ follow from Steps
1 and 2, respectively.
\end{proof}

\subsubsection{How do we detect a crossing?}
\begin{lem}[Detection of a change of range]
\label{lem:marks}For each $a\in\mathcal{L}$ mark the cubes in 
\[
\mathcal{R}_{a}=\mathcal{U}(a/2,a)\cup\mathcal{D}(2a,4a).
\]
Then 
\begin{equation}
\sum_{R\in\mathcal{R}_{a}}v(R)\le3v(Q_{0}).\label{eq:marks}
\end{equation}
Moreover, on every path and for every pair of indices $0\le s\le i\le d(x)$,
\begin{equation}
a\le Z_{i}<2a,\quad Z_{s}\notin(a/2,4a)\quad\Longrightarrow\quad Q_{r}\in\mathcal{R}_{a}\ \text{for some }s<r\le i.\label{eq:hit}
\end{equation}
\end{lem}

\begin{proof}
Both pairs of thresholds have ratio $b/u=2$. Lemma~\ref{lem:cross}
therefore bounds the mass of the upcrossings by $v(Q_{0})$ and that
of the downcrossings by $2v(Q_{0})$. Their sum gives \eqref{eq:marks}.

For \eqref{eq:hit} the hypotheses imply $s<i$. We consider the two
possible positions of $Z_{s}$.

\noindent\textbf{Starting below the range.} If $Z_{s}\le a/2$, let
$r$ be the first index after $s$ with $Z_{r}\ge a$. It exists and
$r\le i$ because $Z_{i}\ge a$. For the pair $(a/2,a)$, the value
at $s$ is low and no high value occurs strictly between $s$ and
$r$. Thus $Q_{r}$ is the first high cube after a low run, so $Q_{r}\in\mathcal{U}(a/2,a)$.

\noindent\textbf{Starting above the range.} If $Z_{s}\ge4a$, take
the first index $r>s$ with $Z_{r}\le2a$. It exists and $r\le i$
since $Z_{i}<2a$. For the pair $(2a,4a)$, the value at $s$ is high
and no low value intervenes before $r$. Thus $Q_{r}\in\mathcal{D}(2a,4a)$.
\end{proof}

\begin{rem}
The cube $Q_{s}$ need not be the first in its run. The mark at $Q_{r}$
was already determined by the rule starting at the root. Consequently
the same family $\mathcal{R}_{a}$ works for every starting index
$s$, including those we will choose later from the values of $B_{i}$.
The marked value $Z_{r}$ may not belong to $[a,2a)$.
\end{rem}

\subsubsection{A single exceptional set for all ranges}

We explain the choice of threshold in the next lemma. Suppose $a\le Z_{i}<2a$
and $R=Q_{r}$ is a marked ancestor of $Q_{i}$ with $B_{i}<2B_{R}$.
Then 
\[
\rho_{i}\le\frac{B_{i}}{Z_{i}}\le\frac{2B_{R}}{a}.
\]
Thus for each marked cube we can use \eqref{eq:cap} with a threshold
depending only on $R$ and $a$. After division by $B_{R}$ this gives
the factor $1/a$.
\begin{lem}[Sum over marked cubes]
\label{lem:cost}For $x\in Q_{0}$ define 
\begin{equation}
Y(x)=\sum_{a\in\mathcal{L}}\sum_{R\in\mathcal{R}_{a}}\frac{1}{B_{R}}\sum_{\substack{P\subseteq R\\
\rho_{P}\le2B_{R}/a
}
}\rho_{P}\mathbf{1}_{P}(x).\label{eq:Y}
\end{equation}
Then $\int_{Q_{0}}Y(x)v(x)dx\le\frac{48}{\eta}v(Q_{0})$. In particular,
there is a set $F_{2}\subseteq Q_{0}$ with $v(F_{2})\le\frac{v(Q_{0})}{4}$
such that $Y(x)\le\frac{192}{\eta}$ on $Q_{0}\setminus F_{2}$.
\end{lem}

\begin{proof}
Fix $a$ and $R\in\mathcal{R}_{a}$. Lemma~\ref{lem:cap} with $h=2B_{R}/a$
yields 
\[
\frac{1}{B_{R}}\sum_{\substack{P\subseteq R\\
\rho_{P}\le2B_{R}/a
}
}\rho_{P}v(P)\le\frac{4}{\eta B_{R}}\frac{2B_{R}}{a}v(R)=\frac{8}{\eta a}v(R).
\]
Integrating \eqref{eq:Y} and applying \eqref{eq:marks} gives 
\[
\int_{Q_{0}}Y(x)v(x)\,dx\le\frac{8}{\eta}\sum_{a\in\mathcal{L}}\frac{1}{a}\sum_{R\in\mathcal{R}_{a}}v(R)\le\frac{24}{\eta}v(Q_{0})\sum_{k\ge0}2^{-k}=\frac{48}{\eta}v(Q_{0}).
\]
Take $F_{2}=\{x\in Q_{0}:Y(x)>192/\eta\}$. Then clearly $Y(x)\leq\frac{192}{\eta}$
on $Q_{0}\setminus F_{2}$ and
\[
v(F_{2})\leq\frac{\eta}{192}\int_{Q_{0}}Y(x)v(x)\,dx\leq\frac{\eta}{192}\frac{48}{\eta}v(Q_{0})=\frac{1}{4}v(Q_{0}).
\]
\end{proof}

\subsubsection{From one range to all ranges}
\begin{lem}[Summation along an initial segment]
\label{lem:assembly}Let $x\in Q_{0}\setminus F_{1}$, let $K_{\eta}$
be the constant in \eqref{eq:band}, and let $Y$ be given by \eqref{eq:Y}.
Then 
\[
\sum^{t}_{i=0}\rho_{i}\le\big(12K_{\eta}+Y(x)\big)B_{t}\qquad(0\le t\le d(x)).
\]
\end{lem}

\begin{proof}
Fix $t\in\{0,\ldots,d(x)\}$. On the chain $Q_{0}\supsetneq\cdots\supsetneq Q_{t}$
through $x$ we have 
\[
\rho_{i}=\frac{v(Q_{i})}{|Q_{i}|},\qquad Z_{i}=Z_{Q_{i}}\ge1,\qquad B_{i}=\max_{0\le j\le i}\rho_{j}Z_{j}.
\]
We first group the indices according to $B_{i}$. Within each group
we then compare the values of $Z_{i}$ with a single scale fixed by
the first index of that group.

\noindent\textbf{Step 1. Partition the indices into blocks.} For
each $\ell\in\mathbb{Z}$ set 
\[
J_{\ell}=\{i\in\{0,\ldots,t\}:2^{\ell}\le B_{i}<2^{\ell+1}\},\qquad\Lambda_{t}=\{\ell\in\mathbb{Z}:J_{\ell}\ne\varnothing\}.
\]
For $\ell\in\Lambda_{t}$ write $s_{\ell}=\min J_{\ell}$ and $u_{\ell}=\max J_{\ell}$.
Since $B_{i}$ is nondecreasing, $B_{s_{\ell}}\le B_{i}\le B_{u_{\ell}}$
whenever $s_{\ell}\le i\le u_{\ell}$. Thus $J_{\ell}$ consists of
all the integers from $s_{\ell}$ to $u_{\ell}$. We continue with
two observations. \\
First, if $r\le i$ belong to the same block $J_{\ell}$, then 
\[
2^{\ell}\le B_{r}\le B_{i}<2^{\ell+1}\le2B_{r}.
\]
Second, the sum of the block maxima is controlled by $B_{t}$. Indeed,
take $m\in\mathbb{Z}$ with $2^{m}\le B_{t}<2^{m+1}$. Since $B_{i}\le B_{t}$
for $i\le t$, every $\ell\in\Lambda_{t}$ satisfies $\ell\le m$.
Hence 
\begin{equation}
\sum_{\ell\in\Lambda_{t}}\max_{i\in J_{\ell}}B_{i}=\sum_{\ell\in\Lambda_{t}}B_{u_{\ell}}\le\sum^{m}_{\ell=-\infty}2^{\ell+1}=2^{m+2}\le4B_{t}.\label{eq:blocks}
\end{equation}
Each block contributes its maximum once, even when several indices
attain that value.

\noindent\textbf{Step 2. Fix a reference scale in each block.} For
every $0\le i\le t$ let $a_{i}$ be the unique element of $\mathcal{L}$
satisfying $a_{i}\le Z_{i}<2a_{i}$. For a fixed $\ell\in\Lambda_{t}$
put 
\[
A_{\ell}=a_{s_{\ell}},\qquad A_{\ell}\le Z_{s_{\ell}}<2A_{\ell}.
\]
While $a_{i}$ may vary with $i\in J_{\ell}$, the value $A_{\ell}$
stays fixed throughout $J_{\ell}$. Split the block into the disjoint
sets 
\[
J^{(1)}_{\ell}=\{i\in J_{\ell}:A_{\ell}/2\le Z_{i}<4A_{\ell}\},\qquad J^{(2)}_{\ell}=J_{\ell}\setminus J^{(1)}_{\ell}.
\]

\noindent\textbf{Step 3. Estimate the indices in the three adjacent
ranges.} The interval $[A_{\ell}/2,4A_{\ell})$ is the disjoint union
of 
\[
[A_{\ell}/2,A_{\ell}),\qquad[A_{\ell},2A_{\ell}),\qquad[2A_{\ell},4A_{\ell}).
\]
Thus $i\in J^{(1)}_{\ell}$ if and only if $i\in J_{\ell}$ and $a_{i}\in\mathcal{A}_{\ell}$,
where 
\[
\mathcal{A}_{\ell}=\{A_{\ell}/2,A_{\ell},2A_{\ell}\}\cap\mathcal{L}.
\]
There are at most three choices. When $A_{\ell}=1$, the first range
contains no $Z_{i}$ since $Z_{i}\ge1$.

Since $x\notin F_{1}$, estimate \eqref{eq:band} is available with
endpoint $u_{\ell}$ for each $a\in\mathcal{A}_{\ell}$. By non negativity
we can extend the sum over $J_{\ell}$ to the entire initial segment
ending at $u_{\ell}$. Consequently, 
\begin{align*}
\sum_{i\in J^{(1)}_{\ell}}\rho_{i} & =\sum_{a\in\mathcal{A}_{\ell}}\sum_{\substack{i\in J_{\ell}\\
a\le Z_{i}<2a
}
}\rho_{i}\\
 & \le\sum_{a\in\mathcal{A}_{\ell}}\sum_{\substack{0\le i\le u_{\ell}\\
a\le Z_{i}<2a
}
}\rho_{i}\le3K_{\eta}B_{u_{\ell}}.
\end{align*}
Summing over the blocks and using \eqref{eq:blocks} yields 
\[
\sum_{\ell\in\Lambda_{t}}\sum_{i\in J^{(1)}_{\ell}}\rho_{i}\le3K_{\eta}\sum_{\ell\in\Lambda_{t}}B_{u_{\ell}}\le12K_{\eta}B_{t}.
\]

\noindent\textbf{Step 4. Locate a marked cube in the same block.}
Fix $i\in J^{(2)}_{\ell}$. To apply Lemma~\ref{lem:marks} at scale
$a_{i}$, we need to show that $Z_{s_{\ell}}\notin(a_{i}/2,4a_{i})$.
There are two possibilities.

\emph{If $Z_{i}\ge4A_{\ell}$,} then $a_{i}\ge4A_{\ell}$, since $4A_{\ell}$
is itself dyadic and $a_{i}$ is the largest dyadic number at most
$Z_{i}$. Thus 
\[
Z_{s_{\ell}}<2A_{\ell}\le a_{i}/2.
\]

\emph{If $Z_{i}<A_{\ell}/2$,} then $a_{i}\le Z_{i}<A_{\ell}/2$.
Both $a_{i}$ and $A_{\ell}$ are powers of two, so $a_{i}\le A_{\ell}/4$.
It follows that 
\[
Z_{s_{\ell}}\ge A_{\ell}\ge4a_{i}.
\]

In either case $Z_{s_{\ell}}\notin(a_{i}/2,4a_{i})$, whereas $a_{i}\le Z_{i}<2a_{i}$.
By \eqref{eq:hit} there exists an index $r_{i}$ such that 
\[
s_{\ell}<r_{i}\le i,\qquad R_{i}:=Q_{r_{i}}\in\mathcal{R}_{a_{i}}.
\]
Choose one such $r_{i}$ for each $i$. Because $J_{\ell}$ is an
interval of integers, $r_{i}$ and $i$ belong to the same block.
By Step 1, $B_{i}<2B_{r_{i}}=2B_{R_{i}}$. Observe that this comparison
does not require $Z_{r_{i}}$ to lie in $[a_{i},2a_{i})$.

\noindent\textbf{Step 5. Sum the remaining indices over all blocks.}
Let $I_{2}=\bigcup_{\ell\in\Lambda_{t}}J^{(2)}_{\ell}$. For each
$i\in I_{2}$, the inequalities $\rho_{i}Z_{i}\le B_{i}$ and $Z_{i}\ge a_{i}$
imply 
\[
x\in Q_{i}\subseteq R_{i},\qquad\rho_{i}\le\frac{B_{i}}{Z_{i}}\le\frac{B_{i}}{a_{i}}<\frac{2B_{R_{i}}}{a_{i}}.
\]
These are exactly the conditions for the triple $(a_{i},R_{i},Q_{i})$
to contribute to the sum 
\[
Y(x)=\sum_{a\in\mathcal{L}}\sum_{R\in\mathcal{R}_{a}}\frac{1}{B_{R}}\sum_{\substack{P\subseteq R\\
\rho_{P}\le2B_{R}/a
}
}\rho_{P}\mathbf{1}_{P}(x).
\]
The case $r_{i}=i$ is included because the inner sum allows $P=R$.
Distinct indices give distinct triples, since the cubes $Q_{i}$ are
distinct. Hence several indices may use the same mark without counting
any summand twice. As $B_{R_{i}}=B_{r_{i}}\le B_{t}$, we obtain 
\[
\frac{1}{B_{t}}\sum_{i\in I_{2}}\rho_{i}\le\sum_{i\in I_{2}}\frac{\rho_{i}}{B_{R_{i}}}\mathbf{1}_{Q_{i}}(x)\le Y(x).
\]
This estimate uses $Y(x)$ only once for the union of all the sets
$J^{(2)}_{\ell}$.

Finally, the blocks partition $\{0,\ldots,t\}$. Adding the bounds
from Steps 3 and 5 gives 
\[
\sum^{t}_{i=0}\rho_{i}=\sum_{\ell\in\Lambda_{t}}\sum_{i\in J^{(1)}_{\ell}}\rho_{i}+\sum_{i\in I_{2}}\rho_{i}\le\big(12K_{\eta}+Y(x)\big)B_{t}.
\]
The argument applies to every $t\le d(x)$ with the same set $F_{1}$
and the same function $Y$.
\end{proof}

\subsection{Gathering all the pieces. Proof of Lemma \ref{lem:select}}

Set $G=Q_{0}\setminus(F_{1}\cup F_{2})$. Each exceptional set has
mass at most $v(Q_{0})/4$, so $v(G)\ge v(Q_{0})/2$. For every $x\in G$,
Lemmas~\ref{lem:cost} and~\ref{lem:assembly} yield 
\[
\sum^{t}_{i=0}\rho_{i}\le(12K_{\eta}+192/\eta)B_{t}\qquad\text{for every }0\le t\le d(x).
\]
Neither exceptional set depends on $t$. This proves \eqref{eq:path}.
We finish recalling that the argument following \eqref{eq:path} gives
\eqref{eq:selection} also at points outside $G$. This ends the proof.

\section{A corollary related to the dual Muckenhoupt--Wheeden problem}

Lerner, Ombrosi and Pérez showed in \cite{LOP} that for every $0<\varepsilon<1$,
\[
\sup_{\lambda>0}\lambda\,w\!\left(\left\{ \frac{|Tf|}{M_{L(\log L)^{1+\varepsilon}}w}>\lambda\right\} \right)\leq c_{T,\varepsilon}\|f\|_{L^{1}}.
\]
Their motivation to pursue such an inequality was the following. Provided
the Muckenhoupt-Wheeden conjecture held then a extrapolation result
from \cite{CUP}, would allow to show that, for instance, for the
Hilbert transform,
\[
\int_{\mathbb{R}}|Hf|^{p}w\leq c\int_{\mathbb{R}}|f|^{p}\left(\frac{Mw}{w}\right)^{p}wdx\qquad1<p<\infty.
\]
Then by duality that would imply that for every $1<p<\infty$
\begin{equation}
\int_{\mathbb{R}}\left(\frac{|Hf|}{Mw}\right)^{p'}w\leq c\int_{\mathbb{R}}\left(\frac{|f|}{w}\right)^{p'}wdx\label{eq:DualizedLOP}
\end{equation}
and hence 
\[
\sup_{\lambda>0}\lambda\,w\!\left(\left\{ \frac{|Hf|}{Mw}>\lambda\right\} \right)\leq c_{T}\|f\|_{L^{1}}
\]
would be a limiting case of \eqref{eq:DualizedLOP}.

Quite recently Osękowski \cite{O} settled the following result. If
$T$ is a Calderón-Zygmund operator, then if $w\in A_{1}$, 
\[
\sup_{\lambda>0}\lambda\,w\!\left(\left\{ \frac{|Tf|}{w}>\lambda\right\} \right)\lesssim[w]_{A_{1}}\|f\|_{L^{1}}
\]
He also provided a direct example showing that for arbitrary weights
\[
\sup_{\lambda>0}\lambda\,w\!\left(\left\{ \frac{|Hf|}{M_{\Phi}w}>\lambda\right\} \right)\lesssim\|f\|_{L^{1}}
\]
does not hold if $\lim_{t\rightarrow\infty}\frac{\Phi(t)}{t\log(\log(e^{e}+t))}=0.$
Very recently it was shown in \cite{RR} that for every $\varepsilon\in(0,1)$,
\[
\sup_{\lambda>0}\lambda\,w\!\left(\left\{ \frac{|Tf|}{M_{L(\log\log L)^{1+\varepsilon}}w}>\lambda\right\} \right)\lesssim\frac{1}{\varepsilon}\|f\|_{L^{1}}
\]
Such a result was established combining results known for sparse operators
from \cite{DLR}, sparse domination \cite{Lerner} and the following
transference principle from \cite{RR}.
\begin{thm}
\label{thm:transferSparse} Let $\mathcal{S}$ be a dyadic sparse
family, $w\geq0$ a weight and $u>0$ be a measurable function $w$-almost
everywhere. Assume that for every $g\geq0$, 
\[
\sup_{t>0}t\,w(\{A_{\mathcal{S}}g>t\})\leq\kappa\int_{\mathbb{R}^{n}}gu.
\]
Then, for every $f\geq0$, 
\[
\sup_{\lambda>0}\lambda\,w\!\left(\left\{ \frac{A_{\mathcal{S}}f}{u}>\lambda\right\} \right)\leq4\kappa\int_{\mathbb{R}^{n}}f.
\]
\end{thm}

Again in the scale $\Phi(t)=t(\log(\log(e^{e}+t)))^{\rho}$, the case
$\rho=1$ remained an open question up until now. Combining the theorem
above, our main result and sparse domination we have the following
result.
\begin{cor}
Let $\mathcal{S}$ be a dyadic $\eta$-sparse family, $w\geq0$ a
weight such that $0<M_{L\log\log L}w<\infty$ a.e. Then, for every
$f\geq0$, 
\[
\sup_{\lambda>0}\lambda\,w\!\left(\left\{ \frac{A_{\mathcal{S}}f}{M_{L(\log\log L)}w}>\lambda\right\} \right)\leq4C_{\eta}\int_{\mathbb{R}^{n}}f.
\]
Consequently for Calderón-Zygmund operators we have that
\[
\sup_{\lambda>0}\lambda\,w\!\left(\left\{ \frac{|Tf|}{M_{L(\log\log L)}w}>\lambda\right\} \right)\lesssim\int_{\mathbb{R}^{n}}f.
\]
\end{cor}

\section*{Acknowledgement}

The author was partially supported by the Spanish Ministry of Science
and Innovation grant PID2022-136619NB-I00 funded by MCIN/AEI/10.13039/501100011033/FEDER,
UE and by Junta de Andalucía grant FQM-354

\section*{Declaration of use of AI}

The ideas for the main results were obtained in a series of chats
with ChatGPT. The author verified, and rewrote several parts of the
paper influenced by AI-generated material, and then used again ChatGPT
to revise the content.

\section*{Conflicts of Interest}

The author has no conflicts of interest to declare.

\section*{Data Availability Statement}

Data sharing is not applicable to this article, as no datasets were
generated or analyzed during the current study.

\end{document}